\documentclass[12pt,a4paper]{article}
\usepackage[margin=23mm,top=21.5mm,bottom=23mm]{geometry}
\usepackage[T1]{fontenc}
\usepackage{lmodern}
\usepackage{amsmath,amssymb,amsthm,mathtools}
\usepackage{microtype,enumitem,tikz}
\usepackage{caption}
\definecolor{linkink}{RGB}{18,65,96}
\usepackage[colorlinks=true,linkcolor=linkink,citecolor=linkink,urlcolor=linkink,
pdfauthor={Liying Kang, Yuanpei Wang, and Xiamiao Zhao},
pdftitle={Bipartite Turan numbers without asymptotic leading coefficients}]{hyperref}
\newtheorem{thm}{Theorem}[section]
\newtheorem{lem}[thm]{Lemma}
\newtheorem{prop}[thm]{Proposition}
\newtheorem{conj}[thm]{Conjecture}

\DeclareMathOperator{\ex}{ex}
\DeclareMathOperator{\tr}{tr}
\DeclareMathOperator{\dist}{dist}
\newcommand{\HH}{H_{\ell}}
\newcommand{\FF}{\mathbb F}
\newcommand{\cP}{\mathcal P}
\newcommand{\cQ}{\mathcal Q}
\newcommand{\cS}{\mathcal S}
\newcommand{\E}{\mathbb E}

\setlist{itemsep=2pt,topsep=4pt,leftmargin=*}
\begin{document}

	\begingroup
	\renewcommand{\thefootnote}{\fnsymbol{footnote}}
	\begin{center}
		{\Large\bfseries Bipartite Tur\'an numbers without asymptotic leading coefficients\par}
		\vspace{1.6em}
		{\large
			Liying Kang\footnote{\raggedright Department of Mathematics, Shanghai University, Shanghai 200444, P.R. China, and Newtouch Center for Mathematics of Shanghai University, Shanghai 200444, P.R. China. Supported by the National Natural Science Foundation of China (Grant Nos.~12571375 and 12331012). Email: \href{mailto:lykang@shu.edu.cn}{\texttt{lykang@shu.edu.cn}}.}%
			\qquad
			Yuanpei Wang\footnote{\raggedright Department of Mathematics, Shanghai University, Shanghai 200444, P.R. China. Email: \href{mailto:boyuan@shu.edu.cn}{\texttt{boyuan@shu.edu.cn}}.}%
			\qquad
			Xiamiao Zhao\footnote{\raggedright Department of Mathematical Sciences, Tsinghua University, Beijing 100084, P.R. China. Email: \href{mailto:zxm23@mails.tsinghua.edu.cn}{\texttt{zxm23@mails.tsinghua.edu.cn}}.}\par}
	\end{center}
	\endgroup
	\setcounter{footnote}{0}
	\vspace{.3em}

\begin{abstract}
Does the Tur\'an number of every bipartite graph admit an asymptotic leading coefficient? Erd\H{o}s and Simonovits conjectured that for every
bipartite graph $H$ containing a cycle, there exist constants $\alpha\in[1,2)$ and $c>0$ such that $\operatorname{ex}(n,H)\sim cn^\alpha.$
In 1981, Erd\H{o}s~\href{https://www.renyi.hu/~p_erdos/1981-16.pdf\#page=6}{%
[\emph{Combinatorica} \textbf{1} (1981), 25--42]} offered a \$500 prize for a proof or disproof of this conjecture.
	
We resolve this longstanding conjecture in the negative by constructing	infinitely many $2$-connected, $2$-degenerate bipartite graphs $H$ for which
$\operatorname{ex}(n,H)=\Theta(n^{3/2})$, yet $\operatorname{ex}(n,H)/n^{3/2}$ does not converge. Moreover, for each such $H$, we determine the exact limit superior of this ratio to be $\sqrt{3}/2$ and characterize all sequences along which it is attained asymptotically.
\medskip

\medskip

\noindent {\bf AMS (2000) subject classification:} 05C35, 05C40, 05C75
\end{abstract}

	\section{Introduction}

	For a graph $H$, the Tur\'an number $\ex(n,H)$ is the maximum number
	of edges in an $n$-vertex graph containing no copy of $H$ as a subgraph.
	All graphs are finite and simple unless otherwise stated. Suppose that
	$\ex(n,H)=\Theta(n^\alpha)$. Must there be a constant $c>0$ such that
	$\ex(n,H)=(c+o(1))n^\alpha$?

	Erd\H os and Simonovits~\cite[p.~378]{ES70} discussed this question for
	a single bipartite graph. Erd\H os~\cite[Section III.2, (1)]{E81} listed
	it among their joint problems. In 1982 they proposed a conjecture for
	finite families containing a bipartite graph~\cite[Conjecture 2]{ES82}.
	We state its single-graph case for graphs containing a cycle.

	\begin{conj}\label{conj}
		For every bipartite graph $H$ containing a cycle, there are real numbers
		$\alpha\ge 1$ and $c>0$ such that $\ex(n,H)=(c+o(1))n^\alpha$.
	\end{conj}

	Erd\H os and Simonovits suggested that $\alpha$ should be rational.
	Erd\H os~\cite[Section 8, (1)]{E88} explicitly asked for a positive finite
	limit with a rational exponent. F\"uredi and Simonovits~\cite[Conjecture 1.6]{FS}
	also included rationality in their formulation. For complete bipartite
	graphs with one part of size two, F\"uredi~\cite{F} proved that for every
	fixed $t\ge2$,
	\[
	\ex(n,K_{2,t})=\left(\frac{\sqrt{t-1}}2+o(1)\right)n^{3/2}.
	\]
	Here $t$ affects the leading coefficient while the exponent stays fixed.

	The rational exponents conjecture asks a different question. Given
	a rational $r\in[1,2]$, is there a graph $F$ with $\ex(n,F)=\Theta(n^r)$?
	Bukh and Conlon~\cite{BC} realized each such $r$ by a finite family.
	Conlon et al.~\cite[Theorem 1.2]{C} present a proof for a single graph.
	Conjecture~\ref{conj} asks for a leading coefficient for a given graph.

	In earlier work~\cite[Theorems 1.1 and 1.2]{WZ}, we disproved the
	finite-family conjecture by forbidding $K_{2,4}$ and a $22$-vertex
	bipartite graph $F$. Excluding $K_{2,4}$ bounds the \emph{codegree}
	of each pair, the number of its common neighbours, by three. Counting
	paths of length two then gives at most $(\sqrt3/2+o(1))n^{3/2}$ edges.
	Near equality, almost every pair has codegree three. Excluding $F$
	restricts how the resulting triples intersect and forces the order
	of the graph to be close to an odd power of three.

	We construct infinitely many single-graph counterexamples $\HH$.
	In an $\HH$-free graph a pair may have codegree $n-2$. We show that
	after deleting $o(n^{3/2})$ edges, pairs of codegree at least four
	account for only $o(n^2)$ paths of length two.

	\subsection{The construction and the main result}

\begin{figure}[!htb]
		\centering
		\begin{tikzpicture}[x=1.29cm,y=.82cm,
			pt/.style={circle,draw,fill=white,minimum size=6.6mm,inner sep=0pt,font=\small},
			tw/.style={rectangle,fill=black,inner sep=0pt,minimum size=4.6pt},
			line width=.65pt]
			\foreach \i in {0,1,2,3}{
				\node[pt] (x\i) at (2*\i,1.45) {$x_{\i}$};
				\node[pt] (y\i) at (2*\i,-1.45) {$y_{\i}$};
			}
			\foreach \i [evaluate=\i as \j using int(\i-1)] in {1,2,3}{
				\node[pt] (b\i) at (2*\i-1,0) {$b_{\i}$};
				\node[tw] (p\i) at (2*\i-1,1.45) {};
				\node[tw] (q\i) at (2*\i-1,-1.45) {};
				\draw (x\j)--(p\i)--(x\i) (y\j)--(q\i)--(y\i) (p\i)--(b\i)--(q\i);
			}
			\node[tw] (p4) at (3,2.43) {};
			\node[tw] (q4) at (3,-2.43) {};
			\node[pt] (f) at (3,3.32) {$f$};
			\node[pt] (t) at (3,-3.32) {$t$};
			\draw (f)--(p4) (t)--(q4);
			\draw[rounded corners=5pt] (x0) |- (p4) -| (x3) (y0) |- (q4) -| (y3);
		\end{tikzpicture}
		\caption{The construction for $\ell=4$. Each square stands for two distinct
			witnesses with the three indicated neighbours. The two rows share
			$b_1,b_2,b_3$ and close with different points $f$ and $t$.}
		\label{fig:H}
	\end{figure}
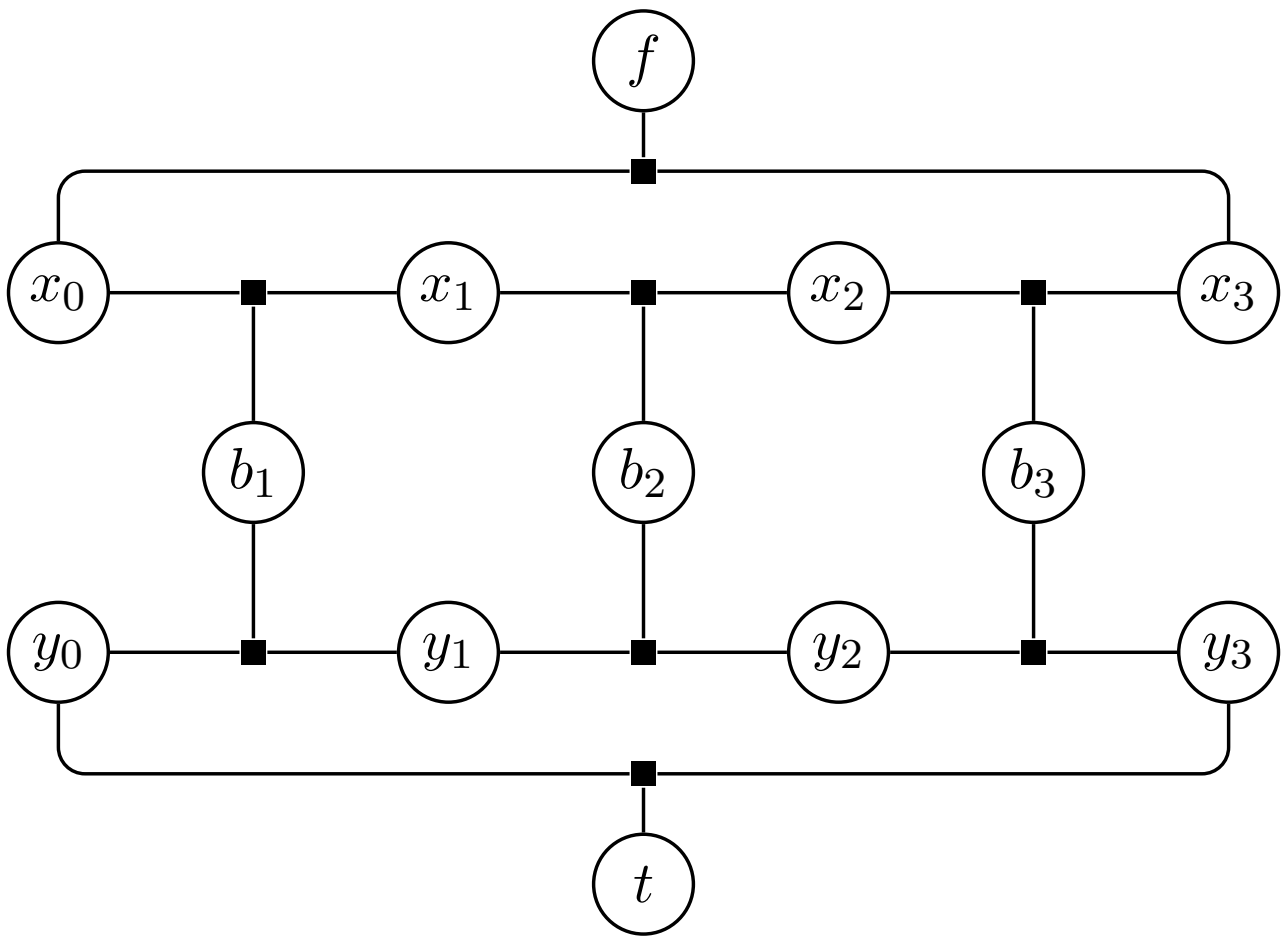

	For even $\ell\ge4$, take the $3\ell+1$ distinct points
	\[
	x_0,\ldots,x_{\ell-1},\quad y_0,\ldots,y_{\ell-1},\quad
	b_1,\ldots,b_{\ell-1},\quad f,t.
	\]
	Define $2\ell$ triples by
	\begin{align*}
		&\{x_{i-1},x_i,b_i\},\quad \{y_{i-1},y_i,b_i\}
		&&(1\le i<\ell),\\
		&\{x_{\ell-1},x_0,f\},\quad \{y_{\ell-1},y_0,t\}. &&
	\end{align*}
	For each triple add two new vertices, called witnesses, each joined to its
	three points. All $4\ell$ witnesses are distinct. These are the only edges
	of the graph $\HH$. See Figure~\ref{fig:H}.

	The rows share $b_1,\ldots,b_{\ell-1}$ and close with distinct points
	$f,t$. In the finite-field construction of Section~\ref{lower}, the
	same alternating sum of the shared points determines both closing
	points. This rules out a copy of $\HH$.

	\begin{thm}\label{main}
		There is an absolute constant $\varepsilon>0$ such that for every
		fixed even integer $\ell\ge58$ the following holds. The graph $\HH$
		is $2$-connected and $2$-degenerate, with $7\ell+1$ vertices and $12\ell$
		edges. Moreover,
		\[
		\frac1{\sqrt2}\le\liminf_{n\to\infty}\frac{\ex(n,\HH)}{n^{3/2}}
		\le \frac{\sqrt3}{2}-\varepsilon
		\quad\text{and}\quad
		\limsup_{n\to\infty}\frac{\ex(n,\HH)}{n^{3/2}}=\frac{\sqrt3}{2}.
		\]
		In fact, $\ex(3^{2j},\HH)/3^{3j}\le \sqrt3/2-\varepsilon$ for every $j\ge j_0(\ell)$.
		For any sequence of integers $n_i\to\infty$,
		\[
		\frac{\ex(n_i,\HH)}{n_i^{3/2}}\longrightarrow \frac{\sqrt3}{2}
		\quad\Longleftrightarrow\quad
		n_i\sim 3^{2j_i-1}\ \text{for some positive integers }j_i .
		\]
	\end{thm}

	In particular, $H_{58}$ has $407$ vertices and $696$ edges.
	For each fixed even $\ell\ge58$, we have $\log\ex(n,\HH)/\log n\to3/2$.
	Thus the exponent in Conjecture~\ref{conj} would have to be $3/2$,
	and the gap between the two limits rules out a leading coefficient.

	We verify the graph properties in Theorem~\ref{main}. There are
	$3\ell+1$ points and $4\ell$ witnesses. Each edge meets just one witness,
	and each witness has degree three, giving $12\ell$ edges.
	In each row the copies of $K_{2,3}$ form a cyclic sequence, with
	consecutive copies meeting in a single point. These $\ell$ intersections
	are distinct. Deleting one vertex leaves every copy connected and
	removes at most one intersection, so each row stays connected.
	The rows still share at least $\ell-2$ points $b_i$, proving
	$2$-connectivity.

	For $2$-degeneracy, delete $f,t$, then the four witnesses of the two
	closing triples, and then $x_0,y_0$. For $i=1,\ldots,\ell-1$ in order,
	delete the four witnesses of the two triples containing $b_i$, followed
	by $b_i,x_i,y_i$. Each witness has already lost a neighbour when it is
	deleted. Each point has at most two remaining neighbours at its deletion.
	Thus every nonempty subgraph has a vertex of degree at most two.

	\subsection{Why the normalized Tur\'an number oscillates}

	Put $N_j=3^{2j-1}$ for $j\ge1$. Section~\ref{lower} gives two lower bounds. At every order,
	$K_{2,3}$-free graphs give the lower bound needed for
	$\ex(n,\HH)=\Theta(n^{3/2})$. At orders $n\sim N_j$, the finite-field
	construction attains $\sqrt3/2$ asymptotically. The first proposition below
	gives the matching upper bound. The second gives a uniform gap away
	from the orders $N_j$.

	\begin{prop}\label{upperprop}
		For every fixed even $\ell\ge58$, every $n$-vertex $\HH$-free graph
		has at most $(\sqrt3/2+o(1))n^{3/2}$ edges.
	\end{prop}

	\begin{prop}\label{rigid}
		For every $\eta>0$ there exists $\delta=\delta(\eta)>0$ such that
		for each even $\ell\ge58$ and all $n\ge n_0(\ell,\eta)$, every
		$n$-vertex $\HH$-free graph $G$ satisfies
		\[
		e(G)\ge\left(\frac{\sqrt3}{2}-\delta\right)n^{3/2}
		\quad\Longrightarrow\quad
		|n/N_j-1|<\eta\quad\text{for some }j\ge1.
		\]
	\end{prop}

	\begin{proof}[Proof of Theorem~\ref{main} from the propositions]
		By Section~\ref{lower}, $\liminf_{n\to\infty}\ex(n,\HH)/n^{3/2}\ge1/\sqrt2$ and
		$\ex(n_i,\HH)/n_i^{3/2}\ge \sqrt3/2-o(1)$ whenever $n_i\sim N_{j_i}$.
		Proposition~\ref{upperprop} gives the matching upper bound at every
		order. This proves the upper limit and one implication.

		Conversely, if $\ex(n_i,\HH)/n_i^{3/2}\to \sqrt3/2$, Proposition~\ref{rigid} applied
		to extremal graphs gives $\min_j|n_i/N_j-1|<\eta$ eventually for every
		$\eta>0$. Choosing a minimizing $j_i$ gives $n_i\sim N_{j_i}$.

		Finally, $3N_i=3^{2i}$ lies between $N_i$ and $N_{i+1}=9N_i$. For every $j$,
		\[
		\frac{3N_i}{N_j}\ge3\quad(j\le i),\qquad
		\frac{3N_i}{N_j}\le\frac13\quad(j\ge i+1).
		\]
		Proposition~\ref{rigid} with $\eta=1/2$ therefore gives
		$\ex(3^{2i},\HH)/3^{3i}<\sqrt3/2-\delta(1/2)$ for all sufficiently large $i$.
		Taking $\varepsilon=\delta(1/2)$ proves the theorem. Only the threshold
		for $i$ depends on $\ell$.
	\end{proof}

	\paragraph{Proof strategy.}
	In Section~\ref{upper} we count weighted closed walks on ordered pairs.
	The two coordinates trace the rows of Figure~\ref{fig:H}. A fourth
	common neighbour of a witness pair lets one row close with a different
	point. If too many paths of length two have endpoints of codegree at
	least four after the edge deletion, we can choose a walk with all the
	required vertices distinct, giving a copy of $\HH$.

	In Section~\ref{orders} we use the walk count again. Although $H_4$
	may occur, few admissible first steps extend to a copy of $H_4$.
	This lets us sample just four steps for every $\ell$. Near equality,
	almost every pair then has a unique completion to a triple.
	Using~\cite[Lemmas 4.1, 4.2 and 5.1]{WZ}, we recover an abelian group
	$K$ of order $(1+o(1))n$ and a subgroup $J$ of order $(1+o(1))\sqrt{3n}$.
	We show that $K$ is a vector space over $\FF_2$ or $\FF_3$.
	The ratio $|J|^2/|K|\to3$ then forces $|K|=3^{2j-1}$ for some $j$.

	\section{Lower bounds}\label{lower}

	Fix an even integer $\ell\ge58$ and put $H=\HH$. We prove
	\[
	\frac{\ex(n,H)}{n^{3/2}}\ge \frac1{\sqrt2}-o(1)\quad(n\to\infty),
	\qquad
	\frac{\ex(n,H)}{n^{3/2}}\ge \frac{\sqrt3}{2}-o(1)\quad\text{if }n\sim N_j,\ j\to\infty.
	\]
	Both arguments use the two witnesses attached to each triple of $H$.

	\paragraph{A bound for all orders.}
	Every triple in the construction of $H$ together with its two witnesses
	spans a $K_{2,3}$. Thus every $K_{2,3}$-free graph is $H$-free.
	By F\"uredi's theorem~\cite{F},
	\[
	\ex(n,H)\ge\ex(n,K_{2,3})=(1/\sqrt2+o(1))n^{3/2}.
	\]

	\paragraph{A construction on the odd powers of three.}
	We next construct an $H$-free graph on $N_j$ vertices with
	$(\sqrt3/2-o(1))N_j^{3/2}$ edges. We use the construction of Lazebnik and
	Mubayi~\cite{LM} in the form given in~\cite[Proposition 2.1]{WZ}.
	Let $q=3^j$ and write $\bar u=u+\FF_3$ for the coset of $u\in\FF_q$
	modulo its additive subgroup $\FF_3$. Put $V_q=\FF_q\times(\FF_q/\FF_3)$, an additive group
	of order $q^2/3=N_j$. For $x,a\in\FF_q$ and $Y,B\in\FF_q/\FF_3$
	define a symmetric relation on $V_q$ by
	\[
	(x,Y)\ \mathcal R\ (a,B) \quad\Longleftrightarrow\quad
	Y+B=\overline{ax}.
	\]
	Each element is related to $q$ elements, one for each $a$. There are $q$
	diagonal pairs, since $2Y=\overline{x^2}$ has a unique solution for each $x$.
	Deleting these diagonal pairs gives a simple graph with degree $q-1$
	at the $q$ affected vertices and degree $q$ elsewhere. It has
	$q(N_j-1)/2$ edges. We check $H$-freeness using the full relation.

	For distinct $P_i=(x_i,Y_i)$, $i=1,2$, a common neighbour in the
	relation is a pair $(a,B)$ satisfying both equations
	$Y_i+B=\overline{ax_i}$. If $x_1=x_2$ there is no solution.
	Otherwise $\overline{a(x_1-x_2)}=Y_1-Y_2$. There are exactly three
	choices of $a$, since each coset has size three and multiplication
	by $x_1-x_2$ is bijective. Each choice determines $B$. All three common neighbours are related to
	$-P_1-P_2$, since adding the two equations
	$Y_i+B=\overline{ax_i}$ and negating gives
	$-Y_1-Y_2+B=\overline{a(-x_1-x_2)}$ in characteristic three. The first coordinate of $-P_1-P_2$ differs
	from both $x_1$ and $x_2$. Thus if two distinct witnesses are related to
	$P_1,P_2$ and to a third point $P_3$, their three common neighbours
	must be $P_1,P_2,-P_1-P_2$. In particular $P_1+P_2+P_3=0$.

	Suppose the graph contains $H$. Identify its points with the
	corresponding elements of $V_q$. Each defining triple has two common
	witnesses, so its three points sum to zero. Consequently
	$x_i=-x_{i-1}-b_i$ and $y_i=-y_{i-1}-b_i$ for $1\le i<\ell$. As $\ell$ is even,
	\[
	f=-x_{\ell-1}-x_0
	=\sum_{i=1}^{\ell-1}(-1)^{i-1}b_i
	=-y_{\ell-1}-y_0=t,
	\]
	contrary to the distinctness of $f,t$. Since $q=\sqrt{3N_j}$, this gives
	\[
	\frac{\ex(N_j,H)}{N_j^{3/2}}\ge\frac{q(N_j-1)}{2N_j^{3/2}}
	=\frac{\sqrt3}{2}\left(1-\frac1{N_j}\right).
	\]
	If $n\sim N_j$, add isolated vertices or delete $o(N_j)$ vertices.
	Deletion costs at most $q$ edges per vertex, hence $o(N_j^{3/2})$
	edges in total. This proves the second bound.

	\section{The upper bound}\label{upper}

	We prove Proposition~\ref{upperprop} for fixed even $\ell\ge58$.
	Write $H=\HH$. All implicit constants and thresholds for $n$ in this
	section may depend on $\ell$.

	\subsection{Counting paths of length two}

	Write $\binom Z2$ for the set of unordered pairs of distinct elements of
	a set $Z$. For a graph $G$ write $N(v)$ for the neighbourhood of $v$, $d(v)=|N(v)|$
	and $\Delta=\max_v d(v)$. For an unordered pair $P=\{u,v\}$ of distinct
	vertices put
	\[
	S_P=N(u)\cap N(v),\qquad r_P=|S_P|.
	\]
	Thus $r_P$ is the codegree of $u,v$. We also write $r_{uv}=r_P$. Write $P\sim Q$ if $P\subseteq S_Q$, or equivalently
	$Q\subseteq S_P$. The pairs $P$ and $Q$ are then disjoint. For fixed $P$ there
	are $\binom{r_P}{2}$ choices of $Q$. We count incidences $(P,Q)$ in the
	indicated order. For positive sequences we use $\sim$ in its usual asymptotic
	sense. Throughout, almost all elements of a finite set means all but a
	proportion $o(1)$ as the order of the graph tends to infinity.

	The $H$-free graph $K_{2,n-2}$ has a pair of codegree $n-2$.
	For the edge bound it suffices to show that, after deleting $o(n^{3/2})$
	edges, pairs of codegree at least four account for only $o(n^2)$ paths
	of length two. For the analysis of near equality in Section~\ref{orders}
	we also need to bound the number of incidences $P\sim Q$ with $r_P=3$
	and $r_Q\ge4$ by $o(n^2)$. This requires a separate estimate, since
	$Q$ contributes $r_Q$ paths but $\binom{r_Q}2$ incidences.

	Put $L=\log n$ and $D=\sqrt n\,L$, the degree bound after the
	deletions in Lemma~\ref{trim}. We split the range $r_Q\ge4$ at $A=n^{1/7}$.

	\begin{prop}\label{cap}
		Let $G$ be an $H$-free graph on $n$ vertices with $\Delta\le D$. Then
		\begin{align}
			\sum_{Q:\,r_Q>A}r_Q
			&=O(n^2L^3/\sqrt A),\label{tail}\\
			\big|\{(P,Q): P\sim Q,\ r_P\le A<r_Q\}\big|
			&=O(n^2/L),\label{mixed}\\
			\sum_{Q:\,4\le r_Q\le A} r_Q^2
			&=O(n^2/L).\label{small}
		\end{align}
		In particular $\sum_{Q:\,r_Q\ge4} r_Q=o(n^2)$.
	\end{prop}

	In Lemma~\ref{embed} the walk count needs $n^{4/\ell}=o(T)$,
	so we want a large cutoff $T$ in Lemma~\ref{incidence}.
	Let $S$ and $I_A$ denote the left sides of~\eqref{tail} and~\eqref{mixed}, respectively.
	With $B=n^{3/2}\sqrt{DT}$, Section~\ref{pairs} gives
	\[
		S=O\big(nD^3/A^4+TnD^2/A+BA\big),\qquad
		I_A=O\big(TS+BA^{3/2}\big).
	\]
	To compare powers of $n$, write $A=n^a$ and $T=n^{t+o(1)}$.
	Applying Lemma~\ref{huge} to $r_Q>A^2$ gives the term $nD^3/A^4$,
	which is $o(n^2)$ only if $a>1/8$. Substituting for $S$ in the bound
	for $I_A$ gives the terms $T^2nD^2/A$ and $BA^{3/2}$, among others.
	Their exponents must be at most two, so $2t\le a$ and $t+3a\le1/2$.
	Thus $t\le1/14$, with equality only at $a=1/7$. We take
	\[
		T=\frac{\sqrt A}{L^4},\qquad B=\frac{n^2}{(AL)^{3/2}}.
	\]
	Multiplying the three terms in the bound for $S$ by $T$ gives
	$n^2/L$, $n^2/L^6$ and $n^2/L^{11/2}$, while $BA^{3/2}=n^2/L^{3/2}$.
	For this choice $n^{4/\ell}/T=n^{4/\ell-1/14}L^4$ tends to zero
	precisely when $\ell>56$, hence the restriction to even $\ell\ge58$.

	We first deduce Proposition~\ref{upperprop} from Proposition~\ref{cap}.
	For $\Delta\le D$ we count paths of length two by their middle vertices
	and by their endpoints. Cauchy--Schwarz and Proposition~\ref{cap} give
	\begin{equation}\label{jensen}
		\frac{2e(G)^2}{n}-e(G)
		\le\sum_v\binom{d(v)}2=\sum_P r_P
		\le 3\binom n2+o(n^2).
	\end{equation}
	In particular $e(G)\le(\sqrt3/2+o(1))n^{3/2}$. We must remove the degree
	condition without losing a positive proportion of the edges.

	\begin{lem}\label{trim}
		From every $H$-free graph on $n$ vertices one can delete $o(n^{3/2})$ edges
		so that the remaining graph has maximum degree at most $\sqrt n\log n$.
	\end{lem}
	\begin{proof}
		Put $b_n=\max_{1\le m\le n}\ex(m,H)/m^{3/2}$. Let $S$ consist of the
		$a=\lfloor n/\sqrt{\log n}\rfloor$ vertices of largest degree in $G$.
		For large $n$ we have $2a\le n$. Take a uniformly random $a$-subset of
		$V(G)\setminus S$ and add it to $S$. Each edge from $S$ to its complement
		appears with probability $a/(n-a)$, so
		\[
		e(S,V(G)\setminus S)\le\frac{n-a}{a}b_n(2a)^{3/2},
		\qquad e(G[S])\le b_na^{3/2}.
		\]
		Isolating $S$ thus costs $O(b_n n\sqrt a)=o(b_n n^{3/2})$ edges.
		Each remaining degree is at most $2b_n n^{3/2}/a$, since the $a$ vertices
		of $S$ had at least that vertex's original degree.

		Suppose $b_n$ is unbounded. Choose orders $n\to\infty$ for which
		$b_n=\ex(n,H)/n^{3/2}\to\infty$, and start with an extremal graph.
		After isolating $S$, greedily colour the edges properly with
		$k=\lceil 4b_n n^{3/2}/a\rceil$ colours. Each edge meets fewer than $k$
		other edges. The $\lceil k/b_n\rceil$ largest colour classes contain at least
		a $1/b_n$ fraction of the remaining edges. Their union has at least
		$(1-o(1))n^{3/2}$ edges and maximum degree at most
		$\lceil k/b_n\rceil=O(\sqrt{n\log n})$. For large $n$ this contradicts
		\eqref{jensen}, since $\sqrt3/2<1$. Thus $b_n=O(1)$.
		The original deletion now costs $o(n^{3/2})$ edges and leaves maximum
		degree $O(\sqrt{n\log n})\le\sqrt n\log n$ for large $n$.
	\end{proof}

	\begin{proof}[Proof of Proposition~\ref{upperprop} assuming Proposition~\ref{cap}]
		Apply Lemma~\ref{trim} and use~\eqref{jensen} on the remaining graph.
		Adding back $o(n^{3/2})$ edges preserves the asserted bound.
	\end{proof}

	\subsection{Weighted closed walks on ordered pairs}

	A step from $(x,y)$ to $(x',y')$ encodes two triples $\{x,x',b\}$
	and $\{y,y',b\}$ with separate witness pairs. A closed walk of length
	$\ell$ traces both rows of Figure~\ref{fig:H} at once. To obtain $H$
	we must avoid unintended identifications and change the shared point
	$b$ on the last step of one row. We address the first condition by
	using the vertices of the host graph as labels.

	We use the method of counting cycles with repeated colours or vertices
	from Janzer~\cite[Lemmas 2.1 and 2.2]{J} and the degree normalization of
	Janzer and Sudakov~\cite[Section 3]{JS}. We give the form needed here,
	where both vertices and edges carry sets of labels and edges may have
	different weights.

	\begin{lem}\label{trace}
		Fix an even integer $k\ge4$. Let $R$ be a nonempty loopless undirected multigraph on at most $n^2$ vertices
		with positive edge weights and no isolated vertices. Let $d_v$ denote the
		sum of the weights of the edges incident with $v$. Each vertex and each edge
		carries at most $s$ labels, where $s$ is fixed. Vertex labels and edge labels
		come from disjoint sets. Adjacent vertices have no common label.
		Suppose that for every vertex $v$ and label $a$,
		\begin{enumerate}[label=(\roman*)]
			\item the total weight of edges from $v$ to vertices carrying $a$ is at most
			$\delta d_v$,
			\item the total weight of edges at $v$ carrying $a$ is at most $\delta d_v$.
		\end{enumerate}
		If $\delta n^{4/k}=o(1)$, then for all sufficiently large $n$ there is a
		closed walk of length $k$ whose $k$ vertex positions and $k$ edge
		positions have pairwise disjoint label sets.
	\end{lem}

	\begin{proof}
		From $u$ choose an incident edge $e$ with probability $w(e)/d_u$.
		The transition matrix $P$ of this walk and its symmetric form $M$ are
		\[
			P_{uv}=\frac{1}{d_u}\sum_{e:\,u\leftrightarrow v}w(e),\qquad
			M=D_{\rm deg}^{1/2}P D_{\rm deg}^{-1/2},\qquad
			D_{\rm deg}=\operatorname{diag}(d_v).
		\]
		The sum includes all parallel edges. By (i), a prescribed vertex
		label appears at the next vertex with probability at most $\delta$.
		By (ii) the same holds for a prescribed edge label on the step.
		For an edge label $a$, form $B_a$ by summing $w(e)/\sqrt{d_ud_v}$
		only over edges from $u$ to $v$ carrying $a$. For a vertex label $a$,
		let $\Pi_a$ be the diagonal projection onto vertices carrying $a$. Put
		\[
			X_E=\sum_a B_a^2,\qquad X_V=\sum_a \Pi_a M^2\Pi_a .
		\]
		For $X=X_E$ or $X_V$, the row sum at $u$ of $D_{\rm deg}^{-1/2}XD_{\rm deg}^{1/2}$
		is the expected number of labels shared by the two edges or by the
		two end vertices, respectively, of a two-step walk from $u$.
		After the first step there are at most $s$ labels to match, each
		with probability at most $\delta$ on the second step. The row sums
		are thus at most $s\delta$. Since the conjugate is nonnegative and $X$
		is symmetric, the operator norm of $X$ is at most $s\delta$.

		Put $m=k-2$. For a real symmetric matrix $C$ and an integer $0\le j\le m$,
		\begin{equation}\label{interpolate}
			\tr(C M^j C M^{m-j})\le \tr(C^2 M^m).
		\end{equation}
		Indeed, in an orthonormal eigenbasis of $M$ the left side is
		$\sum_{u,v} C_{uv}^2\lambda_v^j\lambda_u^{m-j}$, where $\lambda_u$ are the
		eigenvalues of $M$. The absolute value of the product of powers is at most
		$(j/m)|\lambda_v|^m+(1-j/m)|\lambda_u|^m$.
		Now use the symmetry of $C$ and the fact that $m$ is even.
		Similarly, for $2\le j\le k-2$,
		\begin{equation}\label{interpolateV}
			\tr(C M^j C M^{k-j})\le\tr(C M^2C M^{k-2}).
		\end{equation}
		Here $(j,k-j)$ lies between $(2,k-2)$ and $(k-2,2)$. The sums
		corresponding to these two exponent pairs agree by symmetry.

		The trace $\tr(M^k)=\tr(P^k)$ sums the return probabilities over
		all starting vertices. Each closed walk chooses a particular edge at
		each step and has weight equal to the product of its step probabilities.
		For any two edge positions with $j$ steps between them, the total weight
		of walks sharing a label there is at most
		\[
		\sum_a\tr(B_a M^j B_a M^{m-j})
			\le\tr(X_E M^m)
		\le s\delta\tr(M^m).
		\]
		The first inequality uses \eqref{interpolate}. The second holds since
		$M^m$ is positive semidefinite. Summing over labels can count a walk
		more than once, which gives an upper bound. For two nonadjacent vertex
		positions at distance $j$ along the walk, use \eqref{interpolateV} and
		$X_V$ to obtain the same bound. Adjacent positions have
		disjoint vertex labels by assumption.

		Since $P$ is stochastic, $M$ has eigenvalue one. Thus $\tr(M^k)\ge1$
		for even $k$. H\"older's inequality
		applied to the absolute eigenvalues gives
		\[
		\tr(M^{k-2})
		\le n^{4/k}\big(\tr(M^k)\big)^{1-2/k}
		\le n^{4/k}\tr(M^k).
		\]
		There are fewer than $k^2$ pairs of positions of the same type.
		Thus walks with a repeated label have total weight $o(\tr(M^k))$.
	\end{proof}

	We apply Lemma~\ref{trace} with $k=\ell$ below and with $k=\ell-2$
	in Section~\ref{orders}.
	A witness pair $Q$ with $r_Q\ge4$ gives the extra choice needed to
	close the two rows differently. In an $n$-vertex graph $G$, a
	\emph{transition} $(x,x',b,Q,z)$ consists of an unordered pair $Q$
	and four distinct elements $x,x',b,z$ of $S_Q$. Both $\{x,x',b\}$ and
	$\{x,x',z\}$ have witnesses $Q$. We reserve $z$ for the last step.

	We weight transitions to control how often a single label occurs.
	Take nonnegative weights invariant under interchanging $x$ and $x'$.
	Let $m_b(x)$ be the sum of the weights with $x$ and $b$ fixed. Put
	\[
	M_b=\sum_x m_b(x),\qquad M=\sum_b M_b.
	\]
	For any prescribed entries we sum the weights over all choices of the
	remaining entries.

	\begin{lem}\label{embed}
		Suppose that $G$ is $H$-free and $1\le R\le A^2$. Let $U=D/R$ and let $C$
		be a fixed constant. Suppose the following hold.
		\begin{enumerate}[label=(\roman*)]
			\item For all $x,b$ we have $m_b(x)\le C$.
			\item With $b$ fixed, the weight of transitions with a prescribed vertex
			in $Q$ is at most $CU$. The same bound holds with $x$ fixed in place of $b$.
			\item One of the following two bounds holds throughout. With $x,b$ fixed,
			prescribing $x'$ or $z$ gives weight at most $C m_b(x)/T$. Alternatively,
			with $x$ fixed, prescribing $x'$ or $z$ gives weight at most $CU$.
		\end{enumerate}
		Then $M<B/\sqrt R$ for all sufficiently large $n$.
	\end{lem}

	\begin{proof}
		Suppose $M\ge B/\sqrt R$. Pair two transitions having the same $b$ and
		multiply their weights. Sum over the last coordinate of the second
		transition, which we will not use. We obtain an ordered step
		\[
		(x,y)\longrightarrow(x',y')\qquad
		\text{with edge labels }\{b,z\}\cup Q\cup Q',
		\]
		where $Q'$ is the witness pair of the second transition. Keep the individual
		choices of $b,z,Q,Q'$ even when the endpoints agree with those of another
		step. The weight is unchanged under reversal. The total ordered weight
		$W$, the weight $d_0(v)$ leaving $v=(x,y)$, and the average over $n^2$
		ordered pairs are
		\[
		W=\sum_b M_b^2,\qquad d_0(v)=\sum_b m_b(x)m_b(y),\qquad
		\bar d=W/n^2 .
		\]
		By Cauchy--Schwarz and the choice of $B$,
		\begin{equation}\label{avg}
			W\ge M^2/n,\qquad
			\bar d\ge M^2/n^3\ge UT,\qquad
			\frac{nU}{M}\le \sqrt{\frac{D}{nTR}}=o(1).
		\end{equation}

		First discard steps for which the four endpoint entries and six edge
		labels are not all distinct. For a fixed first transition, the second
		can meet any one of its five vertices other than $b$ at $y$ or $y'$
		with weight at most $2C$, by (i) and symmetry. The cost of meeting it
		at a witness is at most $CU$ by (ii). All other required inequalities
		hold within the two transitions. As $U\ge1$, the total discarded weight
		is $O(UM)=o(W)$ by \eqref{avg}.

		Independently assign each vertex of $G$ to one of two classes with equal
		probabilities. Keep a step if its four endpoint entries belong to the
		first class and its six edge labels to the second. Each remaining step
		has probability $2^{-10}$ of being kept. Fix a partition retaining at
		least $cW$ ordered weight, where $c=2^{-11}$. Discard steps of weight zero.
		Identify each remaining step and its
		reverse to form one undirected edge of the same weight. The vertex
		$(x,y)$ carries the labels $\{x,y\}$. The partition separates vertex
		labels from edge labels, and adjacent vertices have disjoint labels.

		Successively delete a vertex $v$ if its current weighted degree is less
		than $(c/8)(d_0(v)+\bar d)$. Each deleted edge accounts for two ordered
		steps. The loss in ordered weight is at most
		\[
		\frac{2c}{8}\sum_v(d_0(v)+\bar d)\le
		\frac{c}{4}(W+n^2\bar d)=\frac{cW}{2}.
		\]
		The remaining multigraph is nonempty, and the degree at each remaining
		$v$ is at least both $cd_0(v)/8$ and $c\bar d/8$.

		At $v=(x,y)$, prescribing $b$ costs at most $C^2$ in the original
		outgoing weight. Prescribing a witness in either pair costs at most
		$2C^2U$, by (ii) and the bound on the other factor. Under the first
		bound in (iii), prescribing $x'$, $y'$ or $z$ costs at most
		$C d_0(v)/T$ per position, by summing the products over $b$.
		Under the second bound it costs at most $C^2U$ per position.
		The same upper bounds apply after the deletions. By \eqref{avg}, both
		conditions of Lemma~\ref{trace} hold with $\delta=O(1/T)$ and $s=6$.
		Here $n^{4/\ell}/T\le n^{-1/406}L^4=o(1)$.

		Take a walk given by Lemma~\ref{trace}. Read its two coordinates as the
		$x_i$ and $y_i$ in the definition of $H$. For the first $\ell-1$ steps
		use $b$ in both triples. On the last step put $f=z$ on the first
		coordinate and $t=b$ on the second. The two witnesses in $Q$ are
		adjacent to $z$ as required. Disjointness of the labels makes all
		points and witnesses distinct, so this is a copy of $H$.
	\end{proof}

	\subsection{Pairs of large codegree}\label{pairs}

	We prove Proposition~\ref{cap}. For the largest codegrees we count
	triples with few common neighbours. We then apply Lemma~\ref{embed}
	with two choices of weights, first to count incidences $P\sim Q$ and
	then to count ordered quadruples in $S_Q$. Put $p=3\ell+1$.

	\begin{lem}\label{huge}
		Under the assumptions of Proposition~\ref{cap}, for each vertex $x$,
		\[
		\sum_{y\ne x:\,r_{xy}\ge p} r_{xy}^3=O(d(x)^3).
		\]
	\end{lem}
	\begin{proof}
		Put $h=7\ell+1$. Call a triple of vertices deficient if it has fewer than $h$ common
		neighbours in $G$. Every $p$-set contains a deficient triple. Otherwise
		map the $p$ points of $H$ bijectively onto that set and choose the $4\ell$
		witnesses one at a time. Each choice has at least $h$ candidates, and
		fewer than $h$ vertices have been used, including all the points.

		For $r=r_{xy}\ge p$, count the incidences between $p$-subsets of
		$S_{\{x,y\}}$ and deficient triples they contain. Each triple lies in $\binom{r-3}{p-3}$ such subsets,
		so there are at least $\binom r3/\binom p3$ deficient triples there.
		A deficient triple in $N(x)$ can occur for fewer than $h$ choices of $y$,
		since $y$ must be a common neighbour of the triple. Summing over $y$ gives
		the result, as $\binom r3$ is bounded below by a positive constant times
		$r^3$ for $r\ge p$.
	\end{proof}

	We next count incidences by placing a bound on $r_P$ and allowing
	$r_Q$ to vary.

	\begin{lem}\label{incidence}
		Let $G$ be as in Proposition~\ref{cap}. Let $1\le R\le A^2$, let $\cP$ be
		any collection of pairs with $r_P\le 2R$, and let $\cQ$ be any collection
		of pairs. Then
		\[
		2\big|\{(P,Q)\in\cP\times\cQ:P\sim Q\}\big|
		\le T\sum_{Q\in\cQ}r_Q+B R^{3/2}
		\]
		for all sufficiently large $n$.
	\end{lem}

	\begin{proof}
		For $Q\in\cQ$ and $b\in S_Q$ put
		\[
		E_Q(b)=\{x\in S_Q\setminus\{b\}:\{b,x\}\in\cP\},\qquad
		u_Q(b)=|E_Q(b)|.
		\]
		The left side counts the choices of $(Q,b,x)$ with $x\in E_Q(b)$, since
		each $P$ has two orderings. Those with $u_Q(b)<T$ contribute at most
		$T\sum_{Q\in\cQ}r_Q$.

		For $u_Q(b)\ge T$ take distinct $x,x'\in E_Q(b)$ and any
		$z\in S_Q\setminus\{x,x',b\}$. Assign the transition $(x,x',b,Q,z)$ weight
		\[
		\frac{1}{R^2(u_Q(b)-1)(r_Q-3)}.
		\]
		All other weights are zero. Here $r_Q\ge u_Q(b)+1$, so for sufficiently
		large $n$ both factors after $R^2$ are positive. The weight for a fixed
		retained $(Q,b,x)$ sums to $1/R^2$. Thus $m_b(x)\le 2$ since $Q$ is one
		of at most $\binom{\lfloor 2R\rfloor}{2}$ pairs in $S_{\{b,x\}}$.
		Prescribing $x'$ or $z$ costs at most a fraction $2/T$ of the weight for
		fixed $Q,b,x$, by the two denominators and $T\to\infty$.
		For fixed $b$ and a prescribed witness $v$, there are at most $D$ choices of
		$x\in N(v)$ and at most $2R$ choices of the other witness. This gives weight
		at most $2D/R$. With $x$ fixed instead, count $b\in N(v)$ in the same way.
		Lemma~\ref{embed} now gives $M<B/\sqrt R$. The retained choices of $(Q,b,x)$
		number $R^2M<B R^{3/2}$.
	\end{proof}

	\begin{proof}[Proof of Proposition~\ref{cap}]
		We have
		\[
		\sum_Q r_Q=\sum_v\binom{d(v)}2\le nD^2/2 .
		\]
		Since $A^2\ge p$ for large $n$, Lemma~\ref{huge} gives
		\[
		\sum_{Q:\,r_Q>A^2}r_Q
		\le A^{-4}\sum_{Q:\,r_Q>A^2}r_Q^3
		=O(nD^3/A^4)=O(n^2 L^3/\sqrt A).
		\]
		For the range $A<r_P\le A^2$, divide the pairs into classes
		$R<r_P\le\min\{2R,A^2\}$ with $R=2^i A<A^2$, $i\ge0$.
		Apply Lemma~\ref{incidence} to such a class $\cP$ and all pairs $Q$.
		The left side equals $\sum_{P\in\cP}r_P(r_P-1)$ and is at least
		$(R/2)\sum_{P\in\cP}r_P$. Consequently
		\[
		\sum_{P\in\cP} r_P=O\big(TnD^2/R+B\sqrt R\big).
		\]
		The sums of $1/R$ and $\sqrt R$ over the intervals are $O(1/A)$ and
		$O(A)$, respectively. Thus the contribution from this range is
		$O(TnD^2/A+BA)=O(n^2/\sqrt A)$, proving \eqref{tail}.

		For \eqref{mixed}, apply Lemma~\ref{incidence} with $R=A$,
		$\cP=\{P:r_P\le A\}$ and $\cQ=\{Q:r_Q>A\}$. By \eqref{tail} the resulting
		bound is
		\[
		O\big(Tn^2 L^3/\sqrt A+BA^{3/2}\big)=O(n^2/L).
		\]

		It remains to prove \eqref{small}. For $4\le r_Q\le A$ let $p_Q$ be the
		proportion of ordered quadruples $(x,x',b,z)$ of distinct elements of
		$S_Q$ for which all six pairs have codegree at most $A$. For each two
		positions the unordered pair is uniform in $\binom{S_Q}{2}$. Hence
		\[
		(1-p_Q)\binom{r_Q}{2}
		\le 6\big|\{P:P\sim Q,\ r_P>A\}\big|.
		\]
		Summing and interchanging the two pairs in \eqref{mixed} gives
		$\sum_{4\le r_Q\le A}(1-p_Q)r_Q^2=O(n^2/L)$.

		For each of the quadruples counted by $p_Q$ give $(x,x',b,Q,z)$ weight
		\[
		\frac{1}{A^2(r_Q-2)(r_Q-3)} .
		\]
		Give every other transition weight zero. Fixing any two point positions
		leaves at most $A^2$ choices for $Q$ by the codegree bound on that pair.
		For each $Q$ there are at most $(r_Q-2)(r_Q-3)$ ways to fill the two
		remaining positions. Thus the weight with two point positions prescribed
		is at most one. With $x$ and a witness $v$ prescribed, there are at most
		$D$ choices for $b\in N(v)$ and at most $A$ choices for the other witness
		since $r_{xb}\le A$. For given $x,b,Q$ the weight is at most $A^{-2}$.
		The resulting bound $D/A$ also holds with $b$ and $v$ prescribed.
		We can therefore use the second bound in Lemma~\ref{embed}(iii) with
		$R=A$. Counting the ordered quadruples gives
		\[
		\sum_{Q:\,4\le r_Q\le A}p_Q r_Q(r_Q-1)
		=A^2 M<BA^{3/2}=n^2/L^{3/2}.
		\]
		This proves \eqref{small}. The last assertion follows from \eqref{tail}
		and \eqref{small} since $L^3/\sqrt A=o(1)$.
	\end{proof}

	\section{The orders of nearly extremal graphs}\label{orders}

	We prove Proposition~\ref{rigid}. The key is to find a finite abelian
	group $K$ and a subgroup $J$ such that
	\[
	|K|\sim n,\qquad |J|\sim\sqrt{3n}.
	\]
	Almost all vertices will be represented in $K$, and a typical
	neighbourhood will differ little from a coset of $J$. We shall show
	that $K$ is a vector space over $\FF_2$ or $\FF_3$. The ratio
	$|J|^2/|K|\to3$ will then force $|K|=3^{2j-1}$ for some $j$.

	\subsection{A reduction to four steps}

	The constant $\delta$ in Proposition~\ref{rigid} must be independent
	of $\ell$. Errors in sampling the two rows of $\HH$ could accumulate
	over $\ell$ steps. We sample the two rows of $H_4$ instead. An $\HH$-free
	graph may contain $H_4$, but only $o(n^3)$ of the first steps defined
	below can extend to a copy under the degree bound of Lemma~\ref{trim}.

	Let $G$ be any graph on $n$ vertices. Form an undirected multigraph $R$
	whose vertices are ordered pairs $(x,y)$ of distinct vertices of $G$.
	Join $(x,y)$ to $(x',y')$ for every choice of $b$ and two unordered
	witness pairs $Q,Q'$ satisfying the following conditions.
	\begin{enumerate}[label=(\roman*)]
		\item The nine vertices $x,y,x',y',b$ and the members of $Q,Q'$ are distinct.
		\item $S_Q=\{x,x',b\}$ and $S_{Q'}=\{y,y',b\}$.
		\item Every pair within either of these two triples has codegree three.
	\end{enumerate}
	Keep different choices as different edges, identifying each choice
	with its reversal. The vertex $(x,y)$ has labels $x,y$ and the edge
	has the five labels in $\{b\}\cup Q\cup Q'$. Call an edge \emph{marked}
	if in one of its two directions it occurs as the first step of a copy
	of $H_4$ in $G$. Thus $(x,y)$ and $(x',y')$ play the roles of
	$(x_0,y_0)$ and $(x_1,y_1)$, $b$ plays the role of $b_1$, and $Q,Q'$
	are the two witness pairs for these triples. There are no additional
	codegree requirements on the remaining steps of the copy.
	Write $M(G)$ for the number of marked edges.

	\begin{lem}\label{mark}
		For each fixed even $\ell\ge58$, if $G$ is $\HH$-free and
		$\Delta\le\sqrt n\log n$, then $M(G)=o(n^3)$.
	\end{lem}
	\begin{proof}
		Suppose that $M(G)\ge\gamma n^3$ for some fixed $\gamma>0$ and
		arbitrarily large $n$. For each marked edge fix a direction and one
		copy of $H_4$ witnessing the mark. Independently assign each vertex
		of $G$ to one of three classes with equal probabilities. Keep a
		marked edge if its four endpoint labels lie in the first class,
		its five edge labels lie in the second, and the other $20$ vertices
		of the chosen copy lie in the third. Each edge survives with probability
		$3^{-29}$. Fix a partition keeping at least $\gamma 3^{-29}n^3$ edges.
		Successively delete vertices of degree less than $\gamma 3^{-29}n/2$.
		Since $R$ has at most $n^2$ vertices, a nonempty multigraph remains.

		At a fixed $(x,y)$, prescribing $b$ allows at most three choices for
		$Q$ from the three common neighbours of $x,b$, and likewise at most
		three choices for $Q'$. These pairs determine $x',y'$. Prescribing
		$x'$ allows at most three choices for $Q$ from the common neighbours
		of $x,x'$. Each determines $b$, leaving at most three choices for
		$Q'$. The same holds for $y'$. A prescribed witness $v$ in $Q$ requires
		$b\in N(v)$, giving at most $9\Delta$ choices. This bound also holds
		for a witness in $Q'$. Thus each label occurs on $O(1+\Delta)$
		incident edges or opposite endpoints at a given vertex.

		Use Lemma~\ref{trace} with unit weights, $s=5$ and $k=\ell-2$.
		The partition separates vertex labels from edge labels. The local bounds
		give $\delta=O_\gamma((1+\Delta)/n)$, so $\delta n^{4/(\ell-2)}=o(1)$.
		Take an edge of the resulting closed walk and consider its chosen copy
		of $H_4$. The other $\ell-3$ edges form a path between the same ordered
		pairs, which we traverse in the direction of the chosen first step.
		The internal vertex labels, new shared points and witnesses of the path
		are pairwise distinct and avoid all nine vertices of the first step
		by the disjointness of the labels.
		The third class keeps them away from the remaining $20$ vertices of
		the copy.

		Replace the first step of the copy by this path. Follow it by the
		second and third steps of the copy, then close with its two distinct
		points $f,t$. This gives $(\ell-3)+2=\ell-1$ steps with common labels
		and one closing step. We have obtained a copy of $\HH$, a contradiction.
	\end{proof}

	We now pass from estimates for fixed $\ell$ to a uniform gap.
	Suppose Proposition~\ref{rigid} fails for some $\eta>0$.
	For each integer $i\ge1$ there is an even $\ell_i\ge58$ for which
	arbitrarily large orders $n$ admit an $H_{\ell_i}$-free graph with
	at least $(\sqrt3/2-1/i)n^{3/2}$ edges and $|n/N_j-1|\ge\eta$ for every
	$j\ge1$. We fix $\ell_i$ before choosing the order. We may then take such an order $n=n_i$
	as large as needed, with $n_i>n_{i-1}$ for $i>1$.
	By Lemma~\ref{trim} delete at most $n^{3/2}/i$ edges to obtain
	a graph $G$ with $\Delta\le\sqrt n\log n$. Define
	\[
	W(G)=\sum_{P:\,r_P\ge4}r_P,\qquad
	I(G)=|\{(P,Q):P\sim Q,\ r_P=3,\ r_Q\ge4\}|.
	\]
	For fixed $\ell_i$, Proposition~\ref{cap} gives $W(G)=o(n^2)$
	and $I(G)=o(n^2)$. Indeed, for $4\le r_Q\le A$ use~\eqref{small},
	and for $r_Q>A$ use~\eqref{mixed}. By taking $n_i$ large enough for
	this $\ell_i$ we can impose $W(G)+I(G)\le n^2/i$ and, by
	Lemma~\ref{mark}, $M(G)\le n^3/i$. Consequently, along the chosen
	sequence,
	\begin{equation}\label{sequence}
		e(G)\sim \frac{\sqrt3}{2}n^{3/2},\qquad W(G)+I(G)=o(n^2),\qquad M(G)=o(n^3).
	\end{equation}
	The edge upper bound follows by counting paths as in~\eqref{jensen}
	using $W(G)=o(n^2)$. From here on all estimates use only
	\eqref{sequence} and the degree bound. In particular they do not depend
	on the lengths $\ell_i$.

	\subsection{From common neighbours to triples}

	Put $X=V(G)$ and $d=\sqrt{3n}$. We say that a pair is \emph{regular}
	if it has codegree three and every pair in its common neighbourhood
	also has codegree three.

	\begin{lem}\label{near}
		We have
		\[
		\sum_{w\in X}(d(w)-d)^2=o(n^2).
		\]
		For all but $o(n^2)$ pairs $P\in\binom X2$, both $P$ and every
		$Q\in\binom{S_P}2$ are regular.
	\end{lem}
	\begin{proof}
		By Cauchy--Schwarz and~\eqref{sequence},
		$\sum_w d(w)^2\ge 4e(G)^2/n=(3-o(1))n^2$. On the other hand
		\[
		\sum_w d(w)^2=2e(G)+2\sum_P r_P
		\le 2e(G)+6\binom n2+2W(G)=(3+o(1))n^2.
		\]
		Expanding the squares proves the first assertion.
		Now $\sum_P r_P=3\binom n2+o(n^2)$ and the total excess above three
		is at most $W(G)$. Thus the total deficit below three is $o(n^2)$.
		All but $o(n^2)$ pairs have codegree three.

		For a pair $P$ of codegree three to be irregular, some $Q\sim P$
		must have codegree different from three. Each $Q$ of codegree at most
		two is incident with at most one pair, and the remaining exceptions
		contribute at most $I(G)$ incidences. Hence only $o(n^2)$ pairs are
		irregular. If a regular $P$ is incident with an irregular $Q$, then
		$r_Q=3$, so this $Q$ is incident with just three pairs.
		This excludes only $o(n^2)$ further choices of $P$.
	\end{proof}

	A partial Steiner triple system on $X$ is a collection of triples of $X$
	in which each pair lies in at most one triple. We say that a pair is
	covered if it lies in a triple of the system. We shall obtain such a
	system from common neighbourhoods, with almost all pairs covered.

	Let $P=\{u,v\}$ satisfy Lemma~\ref{near}. Each of the three
	pairs $Q$ in $S_P$ has a common neighbourhood of the form $\{u,v,w\}$.
	The third point $w$ could a priori depend on $Q$. We use the two rows
	of $H_4$ to show that almost always the three choices agree.

	For $u,v,w\in X$ and $Q\in\binom X2$ put
	\[
	k(u,v,w,Q)=
	\begin{cases}
		1/3,&\text{if }u,v,w\text{ are distinct, } S_Q=\{u,v,w\}
		\text{ and } r_{uv}=r_{uw}=r_{vw}=3,\\
		0,&\text{otherwise}.
	\end{cases}
	\]
	Given $u,v$, choose the output $(w,Q)$ with probability $k(u,v,w,Q)$ and
	declare failure with the remaining probability. There are at most three
	choices since a positive value requires $Q\in\binom{S_{\{u,v\}}}2$ and
	$r_{uv}=3$, and $Q$ determines $w$. By Lemma~\ref{near}, the total success
	probability is one for almost every ordered input. The function $k$ is
	symmetric in its three point arguments. In particular, for fixed $u$ the
	matrix with $(v,w)$ entry $\sum_Q k(u,v,w,Q)$ has all row and column sums
	at most one.

	Choose $x_0,y_0,b_1,b_2,b_3$ independently and uniformly in $X$.
	For $i=1,2,3$ apply this rule to $(x_{i-1},b_i)$ and $(y_{i-1},b_i)$
	to obtain $x_i$ and $y_i$, keeping their witness pairs. Finally apply
	the rule to $(x_3,x_0)$ and $(y_3,y_0)$ to obtain $f$ and $t$.
	Use independent randomness at every call. If a call fails, stop only that
	row. The two rows are independent given $b_1,b_2,b_3$.

	\begin{lem}\label{sample}
		With probability $1-o(1)$ every call succeeds and $f=t$.
	\end{lem}
	\begin{proof}
		With one input fixed and the other uniform, a prescribed output point
		has probability at most $1/n$ by the column sum bound. A prescribed
		witness occurs with probability at most $\Delta/n$, since the uniform
		input must be its neighbour.

		The first bound gives each prescribed prefix $x_0,\ldots,x_i$ mass
		at most $n^{-i-1}$ for $0\le i\le3$. Each ordered input pair thus has
		mass at most $n^{-2}$ at each call, using the fresh input for the first
		three and summing over $x_1,x_2$ for the last. These bounds include
		all earlier successes in that row and hold for either row. Only $o(n^2)$
		inputs can fail, so all eight calls succeed with probability $1-o(1)$.

		\emph{Within a row.} Put $x_4=x_0$, $b_4=f$ and write $Q_i$ for the
		witness pair at step $i$. By symmetry we may interchange $x_i$ and
		$b_i$ in $k$ for $1\le i\le3$. A specified successful row has probability
		\[
			n^{-4}\prod_{i=1}^4 k(x_{i-1},x_i,b_i,Q_i).
		\]
		Thus for collisions jointly with success we may sample four independent
		uniform cycle points and then apply the rule independently to each
		consecutive pair to obtain $(b_i,Q_i)$. We may ignore failures on
		uninvolved edges. Cycle points coincide with probability $O(1/n)$.
		Each edge's three outputs are distinct, avoid its endpoints and hit
		a given nonincident cycle point with probability at most $3/n$.
		Expose one edge and its outputs. Any other edge, even a consecutive one, has an endpoint
		position outside the first. Fix the opposite endpoint and average over
		the fresh one. The first two bounds apply to each exposed output.

		\emph{Between rows.} Fix a successful $x$-row in the original experiment,
		including $b_1,b_2,b_3$. By the uniform start and column sums for fixed
		$b_i$, each $y_i$ has mass at most $1/n$ at any vertex. A prescribed
		witness, even at closure, requires the preceding point to lie in its
		neighbourhood, at cost at most $\Delta/n$. This compares the $y$-points
		and witnesses with the whole first row, including $f$. Interchange
		rows to compare $t$ with the $x$-points and witnesses. Comparisons
		involving the shared inputs were already made within the rows.

		By a union bound, the probability of success with any unintended
		coincidence other than $f=t$ is $O((1+\Delta)/n)=o(1)$.
		In the absence of such coincidences, success with $f\ne t$ gives
		a copy of $H_4$ whose first step is marked by the definition of $k$.
		Each direction of a marked edge specifies $x_0,y_0,b_1$ and both first
		outputs, of joint probability $n^{-3}(1/3)^2$. This contributes at
		most $2M(G)/(9n^3)=o(1)$ by~\eqref{sequence}.
	\end{proof}

	\begin{prop}\label{system}
		There is a partial Steiner triple system $\cS$ on $X$ covering almost every
		pair. For every $F\in\cS$ there is a triple $J\subseteq X$ such that
		\begin{equation}\label{dual}
			S_P=J\quad\text{for every }P\in\binom F2,\qquad
			S_Q=F\quad\text{for every }Q\in\binom J2.
		\end{equation}
		Let $s(u,v)$ be the third point of the triple covering $\{u,v\}$, and
		leave it undefined on all other inputs. If we replace the random rule
		by $s$ in the preceding experiment, all evaluations are defined and
		$f=t$ with probability $1-o(1)$.
	\end{prop}

	\begin{proof}
		Let $\mathcal E$ be the set of ordered inputs with at least two possible
		output points. Make the call producing $f$ last. If all earlier calls
		succeed and its input lies in $\mathcal E$, the conditional probability of
		success with $f\ne t$ is at least $1/3$. This event of reaching
		$\mathcal E$ after all other successes therefore has probability $o(1)$
		by Lemma~\ref{sample}. On the other hand the distribution of the last
		input restricted to these earlier successes has total mass $1-o(1)$ and
		mass at most $n^{-2}$ at each ordered pair. Its mass on $\mathcal E$ is
		at least $|\mathcal E|/n^2-o(1)$, by bounding the mass on the complement.
		Thus $|\mathcal E|=o(n^2)$.

		Take as $\cS$ all triples $F$ for which \eqref{dual} holds. A pair in $F$
		determines $J$, and any pair in $J$ determines $F$, so no two members of
		$\cS$ share a pair. For almost every input $(u,v)$ all three witness pairs
		in $J=S_{\{u,v\}}$ give successful outputs and the output point $w$ is
		unique. Then every pair in $J$ has common neighbourhood $F=\{u,v,w\}$.
		Each pair in $F$ has codegree three by the definition of $k$ and sees
		every element of $J$. This gives \eqref{dual} and proves the coverage.

		On a covered pair the random rule always returns the point given by $s$.
		The probability of reaching any uncovered or diagonal input is $o(1)$
		by the input bounds in Lemma~\ref{sample}. Running the two experiments
		with the same initial choices proves the last assertion.
	\end{proof}

	\subsection{An abelian group from the two rows}

	We seek an abelian group in which $s(x,y)=h-x-y$, as in
	Section~\ref{lower} with $h=0$. In this model, fixing $e$ gives
	$s(e,s(a,x))=a+x-e$, which is addition with origin $e$.
	We therefore look for an $e$ for which this operation is associative
	on almost all triples. We use the fact that $f=t$ with probability
	$1-o(1)$ in the four-step experiment.

	For $a\in X$ define a permutation $T_a$ of $X$ by $T_ax=s(a,x)$ where
	defined and $T_ax=x$ otherwise. The defined entries of a row consist of
	disjoint transpositions, so each $T_a$ is an involution. Products of
	permutations act from right to left. For permutations $P,Q$ put
	\[
	\dist(P,Q)=n^{-1}|\{x\in X:Px\ne Qx\}|.
	\]
	This distance is invariant under left and right multiplication and under
	simultaneous inversion. Since only $o(n^2)$ entries of $s$ are
	missing, there is a set $X_0\subseteq X$ of size $(1-o(1))n$ on which
	each row has $o(n)$ missing entries, uniformly.

	\begin{lem}\label{reverse}
		For all but $o(n^3)$ triples $(a,b,c)\in X^3$,
		\[
		\dist(T_aT_bT_c,T_cT_bT_a)=o(1)
		\]
		with a uniform error bound.
	\end{lem}
	\begin{proof}
		For $\mathbf b=(a,b,c)$ put $P_{\mathbf b}=T_cT_bT_a$. Let
		$p_{\mathbf b}(v)$ be the proportion of starting points for which all
		the partial operations in the first row are defined and the closing
		point $f$ is $v$.
		Given $\mathbf b$, the two starting points in Proposition~\ref{system}
		are independent. Hence
		\[
		\E_{\mathbf b}\sum_{v\in X}p_{\mathbf b}(v)^2=1-o(1).
		\]
		Since $\sum_v p_{\mathbf b}(v)\le1$, the sum of squares is at most
		$\max_v p_{\mathbf b}(v)$. Thus for almost every $\mathbf b$ there is
		$v$ with $p_{\mathbf b}(v)=1-o(1)$, with a uniform error by Markov's
		inequality. For a successful start $x$ with final point $v$ we have
		$s(x,P_{\mathbf b}x)=v$. The triple property gives $T_v x=P_{\mathbf b}x$.
		Thus $\dist(P_{\mathbf b},T_v)=o(1)$. Since $T_v$ is its own inverse,
		$\dist(P_{\mathbf b}^{-1},T_v)=o(1)$ as well. Now
		$P_{\mathbf b}^{-1}=T_aT_bT_c$, so the triangle inequality proves
		the assertion.
	\end{proof}

	\begin{lem}\label{assoc}
		There is an $e\in X$ for which the partial operation
		$a\circ x=s(e,s(a,x))$ is defined on almost every ordered pair, is
		symmetric, and has injective partial rows. For almost every triple
		$(a,x,c)$, both $(a\circ x)\circ c$ and $a\circ(x\circ c)$ are defined
		and equal.
	\end{lem}
	\begin{proof}
		Choose $e\in X_0$ so that Lemma~\ref{reverse} holds with $b=e$ for
		almost all $(a,c)$. This is possible by averaging. Symmetry and row
		injectivity follow from those of $s$. Only $o(n^2)$ pairs fail at the
		first evaluation of $s$. The row of $e$ misses $o(n)$ points, each
		occurring at most $n$ times as an output of $s$, so the second evaluation
		also fails on only $o(n^2)$ pairs.

		Put $A_a=T_eT_a$. The permutation $A_a$ agrees with $a\circ x$ wherever
		the latter is defined. By the choice of $e$,
		\[
		\dist(A_aA_c,A_cA_a)=\dist(T_aT_eT_c,T_cT_eT_a)=o(1)
		\]
		for almost all $(a,c)$. Take independent uniform $a,c,x$. The inner
		operations in $a\circ(c\circ x)$ and $c\circ(a\circ x)$ are both defined
		with probability $1-o(1)$. For the first outer operation, $A_c x$ is
		uniform and independent of $a$, so the probability that $(a,A_cx)$ is a
		missing input is $o(1)$. The same holds for $(c,A_ax)$. The distance
		estimate now gives $a\circ(c\circ x)=c\circ(a\circ x)$ for almost every
		triple. Symmetry gives the stated identity.
	\end{proof}

	We use the following consequence of Wang and Zhao~\cite[Lemmas 4.1 and 4.2]{WZ}.

	\begin{lem}\label{affinelemma}
		Let $s$ be a symmetric partial operation on a set $X$ of size $n\to\infty$,
		defined on all but $o(n^2)$ ordered pairs, with injective partial rows.
		Suppose that $s(u,v)=w$ implies $s(u,w)=v$ and $s(v,w)=u$. If for some $e$
		the operation $s(e,s(a,x))$ has all the properties in Lemma~\ref{assoc},
		then there are a finite abelian group $K$ of order $(1+o(1))n$, a subset
		$U\subseteq X$ of size $(1-o(1))n$, an injection $\phi:U\to K$, and $h\in K$
		such that
		\[
		\phi(s(x,y))=h-\phi(x)-\phi(y)
		\]
		for almost every $(x,y)\in X^2$, with all terms defined.
	\end{lem}

	The operation in Proposition~\ref{system} has the required symmetry,
	injectivity and triple property. Lemma~\ref{assoc} verifies the remaining
	hypothesis of Lemma~\ref{affinelemma}. Identify $U$ with its image in $K$.
	Thus
	\begin{equation}\label{affine}
		s(x,y)=h-x-y
	\end{equation}
	for all but $o(n^2)$ pairs, with $x,y,s(x,y)$ in $U$.

	\subsection{Neighbourhoods and the order of the group}

	To find subgroups of order $(1+o(1))\sqrt{3n}$, we adapt Wang and
	Zhao's argument~\cite[Proposition 5.2]{WZ} to allow for pairs of large
	codegree. We include a short proof of the following form of their
	coset estimate~\cite[Lemma 5.1]{WZ}.

	\begin{lem}\label{coset}
		Let $A$ be a nonempty subset of a finite abelian group $K$ and $h\in K$.
		If $h-x-y\in A$ for a proportion $1-o(1)$ of $(x,y)\in A^2$, then
		there is a coset $C$ of a subgroup $J\le K$ with
		$|A\triangle C|=o(|A|)$ and $|J|=(1+o(1))|A|$.
	\end{lem}

	\begin{proof}
		Put $m=|A|$ and $R_a(x)=h-a-x$. The sum of $|R_a(A)\triangle A|$
		over $a\in A$ is twice the number of exceptional pairs. Thus
		$|R_a(A)\triangle A|=o(m)$ uniformly on some $A_0\subseteq A$ of
		size $(1-o(1))m$. Put $J=A_0-A_0$. Since $R_aR_b(x)=x+b-a$,
		we have $|(A+u)\triangle A|=o(m)$ uniformly
		for $u\in J$. Hence for $u,v\in J$ both $A_0+u$ and $A_0+v$ contain
		all but $o(m)$ elements of $A$. They intersect, giving $u-v\in J$.
		Thus $J$ is a subgroup. A coset $C$ of $J$ contains $A_0$, and
		\[
		(1-o(1))m|J|\le\sum_{u\in J}|A\cap(A+u)|\le m^2,
		\]
		since the sum counts pairs in $A^2$ with difference in $J$.
		It follows that $|J|\sim m$ and $|A\triangle C|=o(m)$.
	\end{proof}

	\begin{proof}[Completion of the proof of Proposition~\ref{rigid}]
		Call $(x,y)\in X^2$ bad if $x=y$, if $s(x,y)$ is undefined, if any of
		$x,y,s(x,y)$ lies outside $U$, or if \eqref{affine} fails. There are
		$o(n^2)$ bad pairs. For $w\in X$ let $b(w)$ count the bad ordered pairs
		in $N(w)^2$. Then
		\begin{equation}\label{bad}
			\sum_{w\in X} b(w)
			\le \sum_{w\in X}d(w)+3\,|\{(x,y):(x,y)\text{ is bad}\}|
			+2\sum_{P:\,r_P\ge4}r_P=o(n^2).
		\end{equation}
		The first term counts the diagonal. Each off-diagonal pair of codegree
		at most three occurs in at most three neighbourhoods. The last term
		counts both orders of every remaining pair and equals $2W(G)=o(n^2)$
		by~\eqref{sequence}.

		By \eqref{bad} and Lemma~\ref{near} there is a set $X_1\subseteq X$ with
		$|X\setminus X_1|=o(n)$ such that $d(w)\sim d$ and $b(w)=o(n)$ uniformly
		for $w\in X_1$. Put $A_w=N(w)\cap U$, viewed as a subset of $K$. Each
		unrepresented neighbour is the first entry of $d(w)$ bad pairs in
		$N(w)^2$. Thus $|N(w)\setminus U|\le b(w)/d(w)=o(d)$ and $|A_w|\sim d$.
		For a pair $(x,y)\in A_w^2$ which is not bad, $w$ is adjacent to
		$s(x,y)$ by~\eqref{dual}, since it is adjacent to $x,y$. Hence $h-x-y\in A_w$ for almost all
		$(x,y)\in A_w^2$. By Lemma~\ref{coset} there are subgroups $J_w\le K$ and
		cosets $C_w$ of $J_w$ such that, uniformly on $X_1$,
		\[
		|J_w|\sim d,\qquad |A_w\triangle C_w|=o(d).
		\]
		Uniformity follows from the uniform error in the hypothesis, or by
		applying the lemma to a sequence of centres with largest relative error.

		For fixed $y\in C_w$ the map $x\mapsto 2y-x$ permutes $C_w$.
		Of the ordered pairs in $N(w)^2$, at most
		$2d(w)|N(w)\setminus (A_w\cap C_w)|=o(n)$ have an entry outside
		$A_w\cap C_w$. Among the others at most $|C_w||C_w\setminus A_w|=o(n)$
		satisfy $2y-x\notin A_w$. The exceptional centres contribute at most
		\[
		\sum_{w\in X\setminus X_1}d(w)^2
		\le 2\sum_{w\in X}(d(w)-d)^2+2d^2|X\setminus X_1|=o(n^2).
		\]
		Consequently, except for $o(n^2)$ ordered pairs in $X^2$, each common
		neighbour of $x,y$ sees the point represented by $2y-x$ whenever the
		pair is covered and satisfies \eqref{affine} with all terms defined.
		Indeed, each exception contributes at least one failed incidence in the
		preceding counts, and a covered pair has three common neighbours.

		For such a pair, any two of its three common neighbours have precisely
		$x,y,h-x-y$ as common neighbours by the second part of \eqref{dual}.
		It follows that $2y-x\in\{x,y,h-x-y\}$. If $2y-x=x$, then
		$2(y-x)=0$. The equality $2y-x=y$ would give $x=y$. The remaining
		possibility gives $3y=h$. As $|U|\sim |K|$, we obtain
		\[
		2(y-x)=0 \quad\text{or}\quad 3y=h
		\qquad\text{for almost every }(x,y)\in K^2 .
		\]

		For independent uniform $x,y\in K$, the elements $y-x$ and $y$ are
		independent and uniform. The solutions of $2u=0$ form a subgroup, and
		the solutions of $3y=h$ are either empty or a coset of a subgroup.
		Each event has probability one or at most $1/2$. If neither had
		probability one, both would fail with probability at least $1/4$.
		Thus, for every sufficiently large graph, either $2u=0$ for every
		$u\in K$ or $3y=h$ for every $y\in K$. In the latter case $h=0$ by
		taking $y=0$.

		Choose $w\in X_1$. Since $|J_w|\sim\sqrt{3n}$ and $|K|\sim n$,
		\[
		\frac{|J_w|^2}{|K|}\longrightarrow 3.
		\]
		If $2K=\{0\}$, then $K$ and $J_w$ are vector spaces over $\FF_2$,
		so this ratio is an integral power of two. No such power lies strictly
		between two and four. Hence eventually $3K=\{0\}$, and $K,J_w$ are
		vector spaces over $\FF_3$. The ratio is then an integral power of
		three and must equal three for all sufficiently large graphs. Writing
		$|J_w|=3^j$ gives $|K|=3^{2j-1}=N_j$. As $|K|\sim n$, we obtain
		$|n/N_j-1|=o(1)$, contradicting the choice of $n=n_i$.
	\end{proof}

	\section*{Declaration of generative AI use}
	The authors used generative AI tools to assist in discussing proof strategies, checking proofs, and improving
exposition.  We take full responsibility for verifying the
	arguments and for the final manuscript.

	\end{document}